\documentclass[10pt,a4paper]{amsart}
\usepackage[foot]{amsaddr}
\usepackage{fullpage} 
\usepackage{amsmath}
\usepackage{amsthm}
\usepackage{amssymb}
\usepackage{mathtools}
\usepackage[only,mapsfrom]{stmaryrd}
\usepackage[colorlinks,citecolor=blue,linkcolor=blue,urlcolor=blue,filecolor=blue,breaklinks]{hyperref}

\newtheorem{thm}{Theorem}
\newtheorem{prop}[thm]{Proposition}
\newtheorem{cor}[thm]{Corollary}
\newtheorem*{thm*}{Theorem}

\theoremstyle{definition}
\newtheorem{defn}[thm]{Definition}

\newcommand{\bZ}{\mathbb{Z}}

\renewcommand{\geq}{\geqslant}
\renewcommand{\leq}{\leqslant}

\title{On the homology of groups of type $\mathrm{F}_n$}

\author{Martin Palmer}
\address{Institutul de Matematică Simion Stoilow al Academiei Române (IMAR), 21 Calea Griviței, 010702 Bucharest, Romania}
\email{mpanghel@imar.ro}

\author{Xiaolei Wu}
\address{Shanghai Center for Mathematical Sciences, Jiangwan Campus, Fudan University, No.2005 Songhu Road, Shanghai, 200438, P.R. China}
\email{xiaoleiwu@fudan.edu.cn}

\date{21 December 2026}

\begin{document}

\begin{abstract}
Let $A_1,A_2,A_3,\ldots$ be a sequence of abelian groups with an untangled recursively enumerable presentation. If the first $n$ are finitely generated, we prove that there exists a group $G$ of type $\mathrm{F}_n$ with integral homology $H_i(G) \cong A_i$ for all $i$. This extends to all $n\geq 1$ a result of Baumslag--Dyer--Miller for the cases $n \in \{1,2\}$. Our argument combines two recent embedding results for groups of type $\mathrm{F}_n$.
\end{abstract}
\maketitle

A group $G$ is of \emph{type $\mathrm{F}_n$} if it admits a classifying CW-complex with finite $n$-skeleton. Considering cellular homology, it follows that its first $n$ integral homology groups are finitely generated. Moreover, by a theorem of Baumslag, Dyer and Miller \cite[Thm A]{BauDyMi83}, if $n\geq 2$, its sequence of integral homology groups $H_1(G), H_2(G), H_3(G), \ldots$ is \emph{recursively enumerable}: they admit countable abelian group presentations $\langle S_i \mid R_i \rangle$ such that the union of the $R_i$ is a recursively enumerable subset of the free abelian group generated by the union of the $S_i$. The aim of this note is to prove the converse under an additional \emph{untangledness} hypothesis.

\begin{defn}[\cite{BauDyMi83}]
An abelian group ($\bZ$-module) presentation $\langle S \mid R \rangle$ is called \emph{untangled} if $R$ is a $\bZ$-basis for the subgroup of the free abelian group $\oplus_S\, \bZ$ that it generates.
\end{defn}

Any abelian group presentation $\langle S \mid R \rangle$ may be replaced by another one $\langle S \mid R' \rangle$ that is untangled, by choosing a $\bZ$-basis. However, there is no guarantee that $R'$ is recursively enumerable if $R$ is.

\begin{thm*}
Let $A_1,A_2,A_3,\ldots$ be a sequence of abelian groups admitting a recursively enumerable sequence of presentations $\langle S_i \mid R_i \rangle$ as above, where the first $n$ presentations are finite. Assume further that each presentation $\langle S_i \mid R_i \rangle$ is untangled. Then there is a group $G$ of type $\mathrm{F}_n$ such that $H_i(G) \cong A_i$ for each $i$.
\end{thm*}

In the case $n=2$, this is precisely the statement of \cite[Thm B]{BauDyMi83}. In the case $n=1$ it follows from \cite[Thm H]{BauDyMi83}, although in this case much less is needed: one only needs $A_1$ finitely generated and each $A_i$ countable. The untangledness condition in the hypotheses of the theorem is non-vacuous, by \cite[\S 3.4]{BauDyMi83}; some ``untangling'' results for recursively enumerable abelian group presentations are given in \cite[Thms C and D]{BauDyMi83}.

\subsection*{Embedding results.}
To prove the theorem, we use two recent embedding results for groups of type $\mathrm{F}_n$. Recall that a group is called \emph{acyclic} if its reduced integral homology is trivial.

\begin{thm}[\cite{PW2025}]
\label{thm:PW}
Every group $G$ of type $\mathrm{F}_n$ embeds into an acyclic group $\mathrm{V}(G)$ of type $\mathrm{F}_n$.
\end{thm}

The group $\mathrm{V}(G)$ is discussed in more detail below.

\begin{thm}[\cite{BM2026}]
\label{thm:BM}
For $n\geq 2$, every group of type $\mathrm{F}_n$ embeds into a group of type $\mathrm{F}_{n+1}$.
\end{thm}

By Higman's embedding theorem \cite{Higman1961}, this is equivalent to saying that for each $n\geq 2$ there is a group of type $\mathrm{F}_n$ containing every recursively presentable group.

\subsection*{Labelled Thompson groups.}

We will need the following facts about labelled Thompson groups. Every group $G$ embeds into its associated \emph{$G$-labelled Thompson group} $\mathrm{V}(G)$, introduced in \cite{Thompson80}, whose elements are represented by pairs of finite rooted binary trees equipped with a $G$-labelled bijection between their leaves. The group $\mathrm{V}(G)$ is of type $\mathrm{F}_n$ if and only if $G$ is of type $\mathrm{F}_n$, by \cite{WuWuZhaoZhou2025}, and it is acyclic for any $G$, by \cite{PW2025} (the combination of these two results gives Theorem \ref{thm:PW}). Moreover, whenever $G$ is recursively presentable, it follows from the presentations for $\mathrm{V}(G)$ described by Tanushevski~\cite{Tanushevski2017} that $\mathrm{V}(G)$ is also recursively presentable and the canonical embedding $G \hookrightarrow \mathrm{V}(G)$ is recursively defined.

\subsection*{Homological realisation and suspension.}
We need two key constructions: a \emph{homological realisation} to realise a given abelian group (equipped with an untangled presentation) as the homology of a group concentrated in degree one, and \emph{suspensions} of a group, which shift homological degrees up by one.

\begin{defn}
\label{defn:hA}
Given an untangled abelian group presentation $\langle S \mid R \rangle$ of an abelian group $A$, its \emph{homological realisation} $hA$ is the amalgamated free product:
\[
hA \coloneqq \mathrm{colim}\bigl(\mathrm{V}(F(R)) \hookleftarrow F(R) \hookrightarrow F(S)\bigr),
\]
where the left-hand inclusion is the canonical embedding into the $F(R)$-labelled Thompson group and the right-hand map is injective because the presentation is untangled.
\end{defn}

\begin{defn}
\label{defn:sG}
Given a group $G$ and an embedding $i \colon G \hookrightarrow P$ into an acyclic group $P$, its \emph{suspension} $sG$ along $i$ is the amalgamated free product:
\[
sG \coloneqq \mathrm{colim}\bigl(P \hookleftarrow G \hookrightarrow P\bigr),
\]
where both inclusions are the embedding $i$.
\end{defn}

Of course, $hA$ depends on the untangled presentation $\langle S \mid R \rangle$ of $A$ and $sG$ depends on the embedding $i$ of $G$, although these are elided from the notation. Suspensions (Definition \ref{defn:sG}) were defined by Baumslag, Dyer and Heller \cite{BaumslagDyerHeller1980} and a construction similar to Definition \ref{defn:hA} is used in \cite{BauDyMi83}. Their homological behaviour is very simple.

\begin{prop}
\label{prop:homology}
The homology of $hA$ is given by $H_1(hA) \cong A$ and $H_i(hA)=0$ for $i\geq 2$. The homology of $sG$ is given by $H_1(sG)=0$ and $H_i(sG) \cong H_{i-1}(G)$ for $i\geq 2$.
\end{prop}
\begin{proof}
This follows from the Mayer-Vietoris sequence of an amalgamated free product of groups, and the fact that untangledness of the presentation of $A$ implies that the map $\oplus_R\, \bZ \to \oplus_S\, \bZ$ is injective.
\end{proof}

Both constructions also preserve recursive enumerability, in the following sense.

\begin{prop}
\label{prop:re-presentation}
If the untangled presentation $\langle S \mid R \rangle$ of $A$ is recursively enumerable, then its homological realisation $hA$ admits a recursively enumerable presentation. If $G$ admits a recursively enumerable presentation, then there exists an embedding $i \colon G \hookrightarrow P$ into an acyclic group so that the suspension $sG$ along $i$ also admits a recursively enumerable presentation.
\end{prop}
\begin{proof}
The second statement is exactly Lemma 6(ii) of \cite{BauDyMi83}. The first one follows from the fact (by \cite{Tanushevski2017}; see above) that $\mathrm{V}(F)$ is recursively presentable for any countably generated free group $F$.
\end{proof}

The behaviour of the constructions $h(-)$ and $s(-)$ with respect to finiteness properties $\mathrm{F}_n$ is governed by the following basic fact (see, for example, \cite[\S 7.2, Ex.~3]{Geoghegan2008}).

\begin{prop}
\label{prop:amalgamated-product-fn}
Let $G$ be the amalgamated free product of a pair of embeddings $G_1 \hookleftarrow H \hookrightarrow G_2$. Suppose that $G_1$ and $G_2$ are of type $\mathrm{F}_n$ and that $H$ is of type $\mathrm{F}_{n-1}$. Then $G$ is also of type $\mathrm{F}_n$.
\end{prop}

It follows that we may homologically realise finitely generated abelian groups by groups of type $\mathrm{F}_\infty$:

\begin{cor}
\label{cor:fg-abelian}
Let $A$ be a finitely generated abelian group. Then $hA$ may be chosen to be of type $\mathrm{F}_\infty$.
\end{cor}
\begin{proof}
Choose a finite presentation $\langle S \mid R \rangle$ of $A$. Since $S$ and $R$ are finite, the free groups $F(S)$ and $F(R)$ are of type $\mathrm{F}_\infty$ (indeed of type $\mathrm{F}$), and hence so is $\mathrm{V}(F(R))$ by \cite{WuWuZhaoZhou2025}. Thus $hA$ is an amalgamated free product of two groups of type $\mathrm{F}_\infty$ over a group of type $\mathrm{F}_\infty$, so it is of type $\mathrm{F}_\infty$ by Proposition \ref{prop:amalgamated-product-fn}.
\end{proof}

\subsection*{Proof of the theorem.}

We will construct the desired group $G$ as the free product $H * K$, where $H$ is of type $\mathrm{F}_\infty$ and has homology groups $A_1,\ldots,A_n$ concentrated in degrees $\leq n$, and where $K$ is of type $\mathrm{F}_n$ and has homology groups $A_{n+1},A_{n+2},\ldots$ concentrated in degrees $\geq n+1$. We construct $H$ and $K$ separately, beginning with $H$, which is the easier part.

\subsubsection*{Low-degree homology.}
Let $A$ be any finitely generated abelian group and let $G = hA$ chosen to be of type $\mathrm{F}_\infty$ by Corollary \ref{cor:fg-abelian}. Now construct $sG$ using the embedding $i \colon G \hookrightarrow \mathrm{V}(G)$ of Theorem \ref{thm:PW}. Its homology is isomorphic to $A$ concentrated in degree $2$ by Proposition \ref{prop:homology} and it is of type $\mathrm{F}_\infty$ by Proposition \ref{prop:amalgamated-product-fn}. By iterating this construction, we may produce a group of type $\mathrm{F}_\infty$ whose reduced homology is concentrated in any given degree and is isomorphic in that degree to any given finitely generated abelian group. If we apply this construction to the given $A_1,\ldots,A_n$ in degrees $1,\ldots,n$ respectively and take the free product, we obtain the desired group $H$.

\subsubsection*{High-degree homology.}
For each $i\geq 1$ we define $G_i = s^{i-1}hA_{n+i}$. By Proposition \ref{prop:homology} its reduced integral homology is isomorphic to $A_{n+i}$ concentrated in degree $i$, and by Proposition \ref{prop:re-presentation} it may be chosen to admit a recursively enumerable presentation. Letting $K_0$ be the free product of $G_i$ over all $i\geq 1$, we obtain a group with recursively enumerable presentation whose integral homology groups are $A_{n+1},A_{n+2},\ldots$. By Higman's embedding theorem \cite{Higman1961}, there is a recursively-defined embedding $K_0 \hookrightarrow P_1$ into a finitely presented group $P_1$. We further embed this into $\mathrm{V}(P_1)$ and let $K_1$ be the suspension of $K_0$ along the composite
\[
K_0 \hookrightarrow P_1 \hookrightarrow \mathrm{V}(P_1).
\]
Since $\mathrm{V}(P_1)$ is finitely presented, hence in particular finitely generated, it follows that $K_1$ is also finitely generated. By Proposition \ref{prop:homology} its integral homology groups are $0,A_{n+1},A_{n+2},\ldots$. Moreover, since $P_1$ is finitely presented, the labelled Thompson group $\mathrm{V}(P_1)$ is recursively presented (by \cite{Tanushevski2017}; see above), and because both embeddings $K_0 \hookrightarrow P_1 \hookrightarrow \mathrm{V}(P_1)$ are recursively defined, it follows that $K_1$ is also recursively presented. Thus, by Higman's embedding theorem again, we may embed $K_1$ into a finitely presented group $P_2$. Repeating the above construction, we embed $P_2$ further into $\mathrm{V}(P_2)$ and let $K_2$ be the suspension of $K_1$ along the composite
\[
K_1 \hookrightarrow P_2 \hookrightarrow \mathrm{V}(P_2).
\]
Since $\mathrm{V}(P_2)$ is finitely presented and $K_1$ is finitely generated, it follows by Proposition \ref{prop:amalgamated-product-fn} that $K_2$ is also finitely presented. By Proposition \ref{prop:homology} its integral homology groups are $0,0,A_{n+1},A_{n+2},\ldots$.

We now claim that, for each $r\geq 1$, there is a group $K_r$ of type $\mathrm{F}_r$ whose integral homology groups are $0,\ldots,0,A_{n+1},A_{n+2},\ldots$, where there are $r$ copies of the trivial group at the beginning of the sequence. We prove this claim by induction on $r$; the base cases $r=1$ and $r=2$ were proven in the paragraph above. For the inductive step we let $r\geq 2$, assume that $K_r$ has already been constructed and construct $K_{r+1}$. To do this, we choose an embedding $K_r \hookrightarrow P_{r+1}$ into a group $P_{r+1}$ of type $\mathrm{F}_{r+1}$ by Theorem \ref{thm:BM}. We further embed this into $\mathrm{V}(P_{r+1})$ and let $K_{r+1}$ be the suspension of $K_r$ along the composite
\[
K_r \hookrightarrow P_{r+1} \hookrightarrow \mathrm{V}(P_{r+1}).
\]
This is of type $\mathrm{F}_{r+1}$ by Proposition \ref{prop:amalgamated-product-fn} and has the correct homology by Proposition \ref{prop:homology}. By induction this completes the proof of the claim.

We now take $K = K_n$ and the desired group is $G = H * K$. This completes the proof of the theorem.

\subsection*{Acknowledgments.}
We thank Claudio Llosa Isenrich and Francesco Fournier-Facio for asking us whether our results in \cite{PW2025} could be used to generalise \cite[Thm B]{BauDyMi83} to the type-$\mathrm{F}_n$ setting for higher $n$, and also for helpful comments on a preliminary draft of this note.
MP was partially supported by grants of the Romanian Ministry of Research, Innovation and Digitization, CNCS - UEFISCDI, project numbers PN-IV-P1-PCE-2023-2001 and PN-IV-P2-2.1-TE-2023-2040, within PNCDI IV. XW is currently a member of LMNS and is supported by NSFC No.~12671087.

\subsection*{AI statement.}
AI was used exclusively for reference search.

\bibliographystyle{alpha}
\bibliography{references.bib}

\begin{thebibliography}{WWZZ25}

\bibitem[BDH80]{BaumslagDyerHeller1980}
G.~Baumslag, E.~Dyer, and A.~Heller.
\newblock The topology of discrete groups.
\newblock {\em J. Pure Appl. Algebra}, 16(1):1--47, 1980.

\bibitem[BDM83]{BauDyMi83}
G.~Baumslag, E.~Dyer, and C.~F. Miller, III.
\newblock On the integral homology of finitely presented groups.
\newblock {\em Topology}, 22(1):27--46, 1983.

\bibitem[BM]{BM2026}
Laurent Bartholdi and Roman Mikhailov.
\newblock Every countable group embeds in a group of type {$\mathrm{FP}_n$}.
\newblock ArXiv:\href{https://arxiv.org/abs/2609.37562}{2609.37562}.

\bibitem[Geo08]{Geoghegan2008}
Ross Geoghegan.
\newblock {\em Topological methods in group theory}, volume 243 of {\em
  Graduate Texts in Mathematics}.
\newblock Springer, New York, 2008.

\bibitem[Hig61]{Higman1961}
Graham Higman.
\newblock Subgroups of finitely presented groups.
\newblock {\em Proc. Roy. Soc. London Ser. A}, 262:455--475, 1961.

\bibitem[PW]{PW2025}
Martin Palmer and Xiaolei Wu.
\newblock Embedding groups into acyclic groups.
\newblock ArXiv:\href{https://arxiv.org/abs/2510.16879}{2510.16879}.

\bibitem[Tan17]{Tanushevski2017}
Slobodan Tanushevski.
\newblock Presentations for a class of generalized {T}hompson's groups.
\newblock {\em Comm. Algebra}, 45(5):2074--2090, 2017.

\bibitem[Tho80]{Thompson80}
Richard~J. Thompson.
\newblock Embeddings into finitely generated simple groups which preserve the
  word problem.
\newblock In {\em Word problems, {II} ({C}onf. on {D}ecision {P}roblems in
  {A}lgebra, {O}xford, 1976)}, volume~95 of {\em Stud. Logic Found. Math.},
  pages 401--441. North-Holland, Amsterdam-New York, 1980.

\bibitem[WWZZ25]{WuWuZhaoZhou2025}
Fan Wu, Xiaolei Wu, Mengfei Zhao, and Zixiang Zhou.
\newblock Embedding groups into boundedly acyclic groups.
\newblock {\em J. Lond. Math. Soc. (2)}, 111(5):Paper No. e70164, 2025.

\end{thebibliography}

\end{document}